\documentclass[a4paper,twoside,reqno]{amsart}

\usepackage[
  paperwidth=210mm,
  paperheight=297mm,
  textwidth=120mm,
  textheight=195mm,
  centering
]{geometry}

\usepackage[pagewise]{lineno}
\usepackage[utf8]{inputenc}

\usepackage{authblk,orcidlink}
\usepackage{hyperref}
\hypersetup{urlcolor=blue, citecolor=red}
\usepackage{amsmath,amsthm,amssymb,xcolor,bbm,mathrsfs,graphicx,float, subcaption}
\usepackage[english]{babel}
\usepackage{fancyhdr}


\title{Social Influence Polarization and Garbage Stabilization in a Stochastic\\ Competition Model}
\author{Hsin-Lun Li}

\date{}
\email{hsinlunl@math.nsysu.edu.tw}

\theoremstyle{definition}
\newtheorem{theorem}{Theorem}

\newtheorem{lemma}[theorem]{Lemma}

\begin{document}\sloppy

\thispagestyle{firstpage}
\maketitle
\begin{center}
    Hsin-Lun Li \orcidlink{0000-0003-1497-1599}
    \centerline{$^1$Department of Applied Mathematics, National Sun Yat-sen University, Kaohsiung 804, Taiwan}
\end{center}
\medskip

\begin{abstract}
   We introduce a stochastic group-competition model for garbage disposal in a population of individuals characterized by their garbage loads and social influences. At each discrete time step, one individual is selected to compete simultaneously against all other individuals, with pairwise winning probabilities determined by a Fermi function of the differences in social influence. A successful challenger disposes of all its garbage, which is redistributed equally among the remaining individuals, while its social influence increases and those of its opponents decrease. We establish that, on a complete graph, almost surely there exists a unique individual who wins infinitely many group competitions, whereas every other individual wins only finitely many times. Consequently, the social influence of the dominant individual tends to positive infinity, while the influences of all other individuals tend to negative infinity. Furthermore, we prove that the garbage distribution stabilizes after a finite random time almost surely. In particular, the dominant individual eventually carries no garbage, and the garbage loads of all individuals remain constant thereafter. These results reveal a connection between reinforcement through stochastic competition and the long-term stabilization of resource redistribution.
\end{abstract}

\section{Introduction}

Competition and resource redistribution are fundamental mechanisms underlying the evolution of many social and economic systems. In social networks, individuals interact with one another and may compete for influence, status, or other resources. Such interactions can generate collective phenomena and substantially affect the distribution of individual characteristics within a population. The mathematical study of these phenomena has attracted considerable attention, particularly in the areas of social dynamics, network science, and evolutionary game theory; see, for example, \cite{castellano2009statistical,watts1998collective,szabo2007evolutionary,nowak2006evolutionary}. Social influence and the evolution of individual opinions have also been investigated through various mathematical models, including the classical approaches of \cite{french1956formal,degroot1974reaching,friedkin1990social}. More recent studies have considered bounded-confidence interactions and stochastic imitation mechanisms; see \cite{rainer2002opinion,lanchier2022consensus,li2024imitation}.

A substantial body of research has examined competitive interactions through evolutionary game dynamics. In particular, pairwise comparison models provide a natural framework in which individuals compare their states or levels of success and update their behavior according to the outcome of an interaction. The Fermi updating rule is widely used in this context because it assigns a probabilistic advantage to the individual with the higher payoff or fitness while retaining the possibility of stochastic fluctuations \cite{traulsen2006stochastic,traulsen2007pairwise,traulsen2006stochasticity}. This approach has been studied extensively in evolutionary games on graphs and other structured populations \cite{ohtsuki2006simple,szabo2007evolutionary}. More generally, the effects of temporal and spatial structures, as well as stochasticity, on evolutionary outcomes have been discussed in \cite{roca2009evolutionary}. These studies provide a useful foundation for understanding how competitive interactions and reinforcement mechanisms influence the long-term behavior of a population.

An alternative perspective on competition concerns the redistribution of undesirable resources, or ``bads,'' among individuals. Unlike conventional resource-allocation problems, in which individuals compete to acquire desirable goods, agents in a garbage-disposal setting seek to transfer their undesirable holdings to others. Strategic exchange of bads has been studied from a game-theoretic perspective by Hirai et al. \cite{hirai2006coalition}. More recently, Li \cite{li2025multilayer} introduced a multilayer garbage disposal game, providing a network-based framework for investigating the redistribution of garbage through social interactions. These studies motivate further investigation of how competitive mechanisms and social influence affect the long-term distribution of undesirable resources.

In this paper, we study a stochastic group-competition model in which each individual is characterized by two state variables: the amount of garbage it carries and its social influence. At each discrete time step, one individual is selected as the challenger and competes simultaneously against all other individuals. The probability of defeating an opponent is determined by a Fermi function of the difference in social influence. The challenger wins the group competition only if it defeats every opponent. Upon winning, the challenger completely disposes of its garbage, while the garbage is redistributed equally among the remaining individuals. At the same time, the winner's social influence increases, whereas the influences of all other individuals decrease by equal amounts. If the challenger fails to defeat at least one opponent, no state changes occur.

The purpose of this study is to understand the long-term interaction between social influence and garbage redistribution. In particular, we address two questions. First, does repeated group competition lead to the emergence of an individual whose social influence eventually dominates that of every other individual? Second, does the resulting influence dynamics induce convergence or stabilization of the garbage distribution?

We establish that, on a complete graph, the answer to both questions is affirmative in a precise sense. Almost surely, there exists a unique individual who wins infinitely many group competitions, whereas every other individual wins only finitely many times. Consequently, the social influence of this individual tends to $+\infty$, while the influences of all other individuals tend to $-\infty$. Thus, the system exhibits almost-sure social influence polarization, with a unique dominant individual emerging from the initially symmetric competition mechanism.

More importantly, this polarization phenomenon has a direct implication for the garbage dynamics. Since every individual other than the dominant one wins only finitely many times, eventually the dominant individual is the only possible winner of a successful group competition. Once this individual wins again, it disposes of all its remaining garbage. Every subsequent successful competition is then won by an individual carrying zero garbage, so no further garbage redistribution takes place. We therefore obtain finite-time stabilization of the entire garbage distribution almost surely. In particular, the limiting garbage distribution need not be concentrated on a single individual; rather, the dominant individual eventually carries no garbage, while the remaining garbage is permanently distributed among the other individuals.

The mathematical analysis relies on a pairwise comparison argument that exploits the complete-graph structure. Although the model involves group competitions, the difference in social influence between any two fixed individuals is unchanged whenever a third individual wins. When either member of the pair wins, however, the difference changes by a fixed amount in favor of the winner. Moreover, the Fermi competition rule implies that the individual with greater social influence has a strictly larger conditional probability of winning than its opponent, given that one of the two wins. These properties yield an outward reinforcement mechanism for the pairwise influence difference. By analyzing the resulting adapted random walk, we establish that two distinct individuals cannot both win infinitely many group competitions. Combined with the fact that successful group competitions occur infinitely often, this gives the unique-dominant-individual result.

The remainder of the paper is organized as follows. Section~\ref{Sec:Model description} introduces the stochastic group-competition model and its transition rules. Section~\ref{Sec:Main results} presents the main results on the emergence of a unique dominant individual and the finite-time stabilization of the garbage distribution. Section~\ref{Sec:Proofs of the Main Results.} develops the technical lemmas and provides the proofs of the main results. Finally, Section~\ref{Sec:Discussion and further study} discusses the implications of the results and several directions for further investigation.

\section{Model description}\label{Sec:Model description}

Let \(K_n=([n],E)\) be the complete graph with vertex set
\([n]=\{1,\ldots,n\}\), where \(n\geq 2\). Each agent \(i\in V\) is characterized by two state variables
at discrete time \(t\):
\[
\begin{aligned}
x_i(t)&\geq 0, &&\text{representing the amount of garbage held by agent }i;\\
P_i(t)&\in\mathbb{R}, &&\text{representing the social influence of agent }i.
\end{aligned}
\]

We assume that the initial total amount of garbage is finite and that the total social influence is zero; that is,
\[
\sum_{i=1}^n x_i(0)=M,
\qquad
\sum_{i=1}^n P_i(0)=0,
\]
where \(M\geq 0\).

The system evolves through a sequence of competitive interactions. At each discrete time step, one agent is selected uniformly at random from \([n]\) as the challenger. The selected agent competes simultaneously against all other \(n-1\) agents. Given the current social influences, the outcome of each pairwise comparison is determined by the Fermi rule. Specifically, the probability that agent \(i\) defeats agent \(j\), conditional on agent \(i\) being selected as the challenger, is
\[
p_{ij}(t)
=
\frac{1}{1+\exp\bigl(-\beta(P_i(t)-P_j(t))\bigr)},
\qquad i\neq j,
\]
where \(\beta>0\) is a parameter measuring the sensitivity of competitive outcomes to differences in social influence. We assume that the pairwise outcomes against the \(n-1\) opponents are conditionally independent given the current state.

The challenger is declared the winner only if it defeats every opponent. Thus, the probability that agent \(i\) wins a competition, conditional on being selected as the challenger, is
\begin{equation*}
  \pi_i(P(t))
=
\prod_{\substack{j=1\\j\neq i}}^n
p_{ij}(t)
=
\prod_{\substack{j=1\\j\neq i}}^n
\frac{1}{1+\exp\bigl(-\beta(P_i(t)-P_j(t))\bigr)}.
\end{equation*}
If the challenger fails to defeat at least one opponent, the competition is unsuccessful and the system remains unchanged.

When agent \(i\) wins, it completely disposes of its garbage by distributing the entire amount equally among the other \(n-1\) agents. In particular, the garbage distribution is updated according to
\[
x_i(t+1)=0
\]
and
\begin{equation*}
x_j(t+1)=x_j(t)+\frac{x_i(t)}{n-1},
\qquad j\neq i.
\end{equation*}
At the same time, the winner's social influence increases by a fixed amount \(a>0\), while the influence of each opponent decreases by \(a/(n-1)\). Hence,
\[
P_i(t+1)=P_i(t)+a
\]
and
\begin{equation*}
P_j(t+1)=P_j(t)-\frac{a}{n-1},
\qquad j\neq i.
\end{equation*}
If the competition is unsuccessful, we set
\begin{equation*}
x_j(t+1)=x_j(t),
\qquad
P_j(t+1)=P_j(t),
\qquad j\in [n].
\end{equation*}

It follows directly from the update rules that both the total amount of garbage and the total social influence are conserved throughout the evolution:
\begin{equation*}
\sum_{i=1}^n x_i(t)=M,
\qquad
\sum_{i=1}^n P_i(t)=0,
\qquad t\geq 0.
\end{equation*}

The objective of this study is to investigate the long-term behavior of the social influences and the garbage distribution under this group-competition mechanism. In particular, we are interested in whether a unique dominant agent emerges almost surely and whether the garbage distribution eventually stabilizes.

\section{Main results}\label{Sec:Main results}

Throughout this section, we consider the stochastic group-competition model on the complete graph \(K_n\), where \(n\geq 2\), with parameters \(a>0\) and \(\beta>0\). Let \(N_i(t)\) denote the number of successful group competitions won by agent \(i\) during the first \(t\) time steps. In particular, an unsuccessful competition does not contribute to any \(N_i(t)\).

Our main result establishes the emergence of a unique dominant agent in terms of social influence. More precisely, one agent wins infinitely many group competitions, whereas every other agent wins only finitely many. This asymptotic behavior also implies that the garbage distribution eventually becomes constant.

\begin{theorem}[Emergence of a unique dominant agent]\label{Thm:Emergence of a unique dominant agent}
    There exists a random agent \(I\in [n]\) such that, almost surely,
\[
\lim_{t\to\infty}N_I(t)=\infty,
\]
while
\[
\sup_{t\geq 0}N_j(t)<\infty
\qquad\text{for every }j\neq I.
\]
Consequently, the social influences satisfy
\[
\lim_{t\to\infty}P_I(t)=+\infty
\]
and
\[
\lim_{t\to\infty}P_j(t)=-\infty
\qquad\text{for every }j\neq I.
\]

In particular,
\[
\lim_{t\to\infty}
\left(\max_{1\leq i\leq n}P_i(t)
-\min_{1\leq i\leq n}P_i(t)\right)=\infty
\qquad\text{almost surely}.
\]
\end{theorem}

The next theorem describes the corresponding behavior of the garbage distribution.

\begin{theorem}[Finite-time stabilization of the garbage distribution]\label{Thm:Finite-time stabilization of the garbage distribution}
    Let \(I\) be the random agent identified in Theorem~\ref{Thm:Emergence of a unique dominant agent}. Then, almost surely, there exists a finite random time \(T\) such that
\[
x_i(t)=x_i(T)
\qquad
\text{for every }i\in [n]
\text{ and every }t\geq T.
\]
Moreover,
\[
x_I(t)=0
\qquad\text{for every }t\geq T.
\]
\end{theorem} 

Thus, the garbage distribution becomes permanently fixed after a finite random time, and the agent whose social influence diverges to \(+\infty\) eventually carries no garbage.


Theorem~\ref{Thm:Finite-time stabilization of the garbage distribution} does not imply that all garbage is eventually concentrated on a single agent. Rather, it establishes that the dominant agent eventually disposes of all its garbage and subsequently wins every successful group competition. Since its garbage is then zero, all subsequent successful competitions leave the garbage distribution unchanged.

The limiting distribution may therefore depend on the random history of the process. In particular, the theorem does not assert that the remaining garbage is concentrated on one agent.

\section{Proofs of the Main Results.}\label{Sec:Proofs of the Main Results.}

We first establish that successful group competitions occur infinitely often. We then investigate the evolution of the influence difference between an arbitrary pair of agents. Throughout this section, let
\[
\sigma(z)=\frac{1}{1+e^{-z}},\qquad z\in\mathbb R.
\]

\begin{lemma}[Infinitely many successful group competitions]\label{Lemma:Infinitely many successful group competitions}
    Almost surely, infinitely many successful group competitions occur.
\end{lemma}

\begin{proof}
    At any time \(t\), choose an agent \(i^*(t)\) with maximal social influence. Then
\[
P_{i^*(t)}(t)\geq P_j(t)
\qquad\text{for every }j\neq i^*(t).
\]
Consequently,
\[
\frac{1}{1+\exp[-\beta(P_{i^*(t)}(t)-P_j(t))]}
\geq \frac12
\]
for every \(j\neq i^*(t)\). The conditional probability that the selected challenger is \(i^*(t)\) and defeats every other agent is therefore at least
\[
\frac{1}{n}\left(\frac12\right)^{n-1}
=\frac{1}{n2^{n-1}}.
\]
Thus, the conditional probability of a successful group competition at each time step is uniformly bounded below by a positive constant. It follows from the conditional Borel--Cantelli lemma that successful group competitions occur infinitely often almost surely. 
\end{proof} 

\begin{lemma}[Pairwise reinforcement]\label{Lemma:Pairwise reinforcement}
    Fix two distinct agents \(i\) and \(j\), and define
\[
D_{ij}(t)=P_i(t)-P_j(t).
\]
If an agent \(k\notin\{i,j\}\) wins a group competition, then \(D_{ij}(t)\) remains unchanged. If \(i\) wins, \(D_{ij}\) increases by
\[
h=\frac{an}{n-1},
\]
whereas if \(j\) wins, it decreases by \(h\).

Moreover, at any time when the state is \(P=(P_1,\ldots,P_n)\),
\[
\frac{\pi_i(P)}{\pi_j(P)}
=
e^{\beta(P_i-P_j)}
\prod_{k\neq i,j}
\frac{1+e^{-\beta(P_j-P_k)}}
     {1+e^{-\beta(P_i-P_k)}},
\]
where
\[
\pi_i(P)=\prod_{k\neq i}\sigma\bigl(\beta(P_i-P_k)\bigr)
\]
is the conditional probability that agent \(i\) wins, given that \(i\) is selected as challenger.

In particular, if \(P_i>P_j\), then
\[
\frac{\pi_i(P)}{\pi_j(P)}
>e^{\beta(P_i-P_j)}.
\]
\end{lemma}

\begin{proof}
    If \(i\) wins, its influence increases by \(a\), while the influence of \(j\) decreases by \(a/(n-1)\). Hence
\[
D_{ij}(t+1)-D_{ij}(t)
=a+\frac{a}{n-1}
=\frac{an}{n-1}.
\]
The corresponding calculation for a win by \(j\) gives the negative of this quantity. If \(k\notin\{i,j\}\) wins, both \(P_i\) and \(P_j\) decrease by \(a/(n-1)\), so their difference is unchanged.

For the probability ratio, we have
\[
\begin{aligned}
\frac{\pi_i(P)}{\pi_j(P)}
&=
\frac{\sigma(\beta(P_i-P_j))}
     {\sigma(\beta(P_j-P_i))}
\prod_{k\neq i,j}
\frac{\sigma(\beta(P_i-P_k))}
     {\sigma(\beta(P_j-P_k))}\\
&=
e^{\beta(P_i-P_j)}
\prod_{k\neq i,j}
\frac{1+e^{-\beta(P_j-P_k)}}
     {1+e^{-\beta(P_i-P_k)}}.
\end{aligned}
\]
If \(P_i>P_j\), then
\[
1+e^{-\beta(P_j-P_k)}
>
1+e^{-\beta(P_i-P_k)}
\]
for every \(k\neq i,j\). Every factor in the product is therefore strictly greater than one, proving the assertion. 
\end{proof} 

\begin{lemma}[Escape of an adapted random walk]\label{Lemma:Escape of an adapted random walk}
Let $(Z_r)_{r\geq 0}$ be an adapted process with respect to a
filtration $(\mathcal F_r)_{r\geq 0}$, satisfying
\[
Z_{r+1}-Z_r\in\{-h,h\},
\qquad h>0,
\]
and
\[
\mathbb P(Z_{r+1}=Z_r+h\mid\mathcal F_r)
\geq \sigma(\beta Z_r)
\]
almost surely, where $\beta>0$. Then, almost surely, exactly one
of the following alternatives holds:
\[
Z_r\longrightarrow+\infty
\qquad\text{or}\qquad
Z_r\longrightarrow-\infty.
\]
Moreover,
\[
\#\{r\geq0:Z_{r+1}-Z_r=-h\}<\infty
\quad\text{on }\{Z_r\to+\infty\},
\]
almost surely.

If the inequality in the assumption is replaced by equality, that is,
\[
\mathbb P(Z_{r+1}=Z_r+h\mid\mathcal F_r)
=\sigma(\beta Z_r)
\]
almost surely, then we also have
\[
\#\{r\geq0:Z_{r+1}-Z_r=h\}<\infty
\quad\text{on }\{Z_r\to-\infty\},
\]
almost surely.
\end{lemma}

\begin{proof}
    We first show that the process visits every fixed bounded interval only finitely many times.

Fix \(R>0\), and consider the interval
\[
C_R=[-R,R].
\]
Since \(\beta>0\), we have
\[
p_R:=\sigma(\beta R)>\frac12.
\] Whenever \(Z_r\geq R\), the conditional probability of an upward step is at least \(p_R\). Define
\[
f(\lambda)=p_Re^{-\lambda h}
+(1-p_R)e^{\lambda h}.
\]
Since \(p_R>1/2\), we have
\[
f(0)=1
\quad\text{and}\quad
f'(0)=h(1-2p_R)<0.
\]
By the definition of the derivative, there exists \(\delta>0\)
such that
\[
\frac{f(\lambda)-f(0)}{\lambda}<0,
\qquad 0<\lambda<\delta.
\]
Thus, choosing any \(\lambda\in(0,\delta)\), we obtain
\[
f(\lambda)<f(0)=1.
\]
Consequently,
\[
p_Re^{-\lambda h}
+(1-p_R)e^{\lambda h}<1.
\]
Let
\[
q_r=\mathbb P(Z_{r+1}-Z_r=h\mid\mathcal F_r).
\]
It follows that, while \(Z_r\geq R\), we have
\begin{align*}
&\mathbb E\left[
e^{-\lambda(Z_{r+1}-Z_r)}
\mid\mathcal F_r
\right]\\
&=e^{-\lambda h}q_r+e^{\lambda h}(1-q_r)\\
&=-q_r(e^{\lambda h}-e^{-\lambda h})+e^{\lambda h}\\
&\leq -p_R(e^{\lambda h}-e^{-\lambda h})+e^{\lambda h}\\
&=p_Re^{-\lambda h}+(1-p_R)e^{\lambda h}<1,
\end{align*}
Let
\[
\tau_R=\inf\{r\geq0:Z_r<R\}
\]
and define the stopped process
\[
Y_r=e^{-\lambda Z_{r\wedge\tau_R}},
\qquad r\geq0.
\]
Since \((e^{-\lambda Z_r})_{r\geq0}\) is a supermartingale before entering
\((-\infty,R)\), the stopped process \((Y_r)_{r\geq0}\) is also a
supermartingale. In particular, by the optional stopping theorem, for every
\(N\geq0\),
\[
\mathbb E[Y_N]\leq \mathbb E[Y_0]
=e^{-\lambda L},
\]
where we have used \(Z_0=L>R\).

For \(\tau_R<\infty\), we have \(Z_{\tau_R}<R\). Hence,
\[
\begin{aligned}
e^{-\lambda L}&\ge\mathbb E[Y_N]\\
&\geq \mathbb E[Y_N\mid\tau_R\leq N]
   \mathbb P(\tau_R\leq N)\\
&=\mathbb E[e^{-\lambda Z_{\tau_R}}
   \mid\tau_R\leq N]\mathbb P(\tau_R\leq N)\\
&\geq e^{-\lambda R}\mathbb P(\tau_R\leq N).
\end{aligned}
\]
It follows that
\[
\mathbb P(\tau_R\leq N)
\leq e^{-\lambda(L-R)}.
\]

Letting \(N\to\infty\) and using continuity of probability from
below, we obtain
\[
\mathbb P(\tau_R<\infty)
\leq e^{-\lambda(L-R)}.
\]
Finally, by the definition of \(\tau_R\),
\[
\{\tau_R<\infty\}
=
\left\{\inf_{r\geq0}Z_r<R\right\}.
\]
Consequently,
\[
\mathbb P\left(\inf_{r\geq0}Z_r<R\right)
\leq e^{-\lambda(L-R)}.
\]
We next show that the process visits every fixed bounded interval
only finitely many times almost surely.

Fix \(R>0\), and let
\[
C_R=[-R,R].
\]
By the preceding estimate, if the process starts from any
\(z>R\), then
\[
\mathbb P_z\left(\inf_{r\geq0}Z_r<R\right)
\leq e^{-\lambda(z-R)}.
\]
Here, \(\mathbb P_z\) denotes the probability law of the process
started from \(Z_0=z\). The same estimate applies conditionally
when the process is started at a stopping time.

Choose \(L>R\) sufficiently large that
\[
e^{-\lambda(L-R)}<\frac12.
\]
Let \(m\) be a positive integer such that
\[
-R+mh\geq L.
\]
Choose \(B>0\) large enough that
\[
[-R,R+mh]\subseteq[-B,B].
\]
By the assumption on the transition probabilities, whenever
\(|Z_r|\leq B\),
\[
\mathbb P(Z_{r+1}=Z_r+h\mid\mathcal F_r)
\geq c_B,
\qquad
c_B:=\sigma(-\beta B)>0.
\]
Consequently, starting from any \(z\in C_R\), the conditional
probability that the next \(m\) increments are all equal to \(h\)
is at least \(c_B^m\). On this event,
\[
Z_m=z+mh\geq -R+mh\geq L.
\]

Once the process reaches a state at least \(L\), the preceding
supermartingale estimate implies that the conditional probability
of never entering \((-\infty,R)\) again is at least
\[
1-e^{-\lambda(L-R)}>\frac12.
\]
It follows that, starting from any \(z\in C_R\), the conditional
probability of making \(m\) consecutive upward steps and
subsequently never returning to \(C_R\) is at least
\[
\varepsilon_R:=\frac12c_B^m>0.
\]

We now use this uniform lower bound to show that \(C_R\) is
visited only finitely many times. Define the successive visit
times, separated by at least \(m\) steps, by
\[
T_1=\inf\{r\geq0:Z_r\in C_R\}
\]
and, recursively,
\[
T_{k+1}=\inf\{r\geq T_k+m:Z_r\in C_R\},
\qquad k\geq1,
\]
with the convention that the infimum of the empty set is
\(\infty\).

Following the preceding argument, we obtain
\[
\mathbb P(T_{k+1}<\infty\mid T_k<\infty)
\leq1-\varepsilon_R.
\]
Since
\[
\{T_{k+1}<\infty\}\subseteq\{T_k<\infty\},
\]
it follows that
\[
\begin{aligned}
\mathbb P(T_{k+1}<\infty)
&=\mathbb P(T_{k+1}<\infty\mid T_k<\infty)
  \mathbb P(T_k<\infty)\\
&\leq(1-\varepsilon_R)\mathbb P(T_k<\infty).
\end{aligned}
\]
By induction and the fact that $\mathbb P(T_1<\infty)\leq1$,
we obtain
\[
\mathbb P(T_k<\infty)
\leq(1-\varepsilon_R)^{k-1}.
\]
Letting \(k\to\infty\), we obtain
\[
\mathbb P(T_k<\infty\text{ for every }k)=0.
\]
Since infinitely many visits to \(C_R\) would imply infinitely
many visits separated by at least \(m\) steps, it follows that
\[
\mathbb P\bigl(Z_r\in C_R
\text{ infinitely often}\bigr)=0.
\]

Thus, for every fixed \(R>0\), the process visits \(C_R\)
only finitely many times almost surely.

Applying this result simultaneously to all \(R\in\mathbb Z^+\),
we obtain
\[
\mathbb P\left(
\forall R\in\mathbb Z^+,\ 
|Z_r|>R\text{ for all sufficiently large }r
\right)=1.
\]
Hence,
\[
|Z_r|\longrightarrow\infty
\qquad\text{almost surely}.
\]

Since the increments of \(Z_r\) are either \(+h\) or \(-h\),
the process cannot move from above \(R\) to below \(-R\), or
vice versa, in a single step, provided \(2R>h\).
Therefore, once the process remains outside \([-R,R]\)
permanently, it must remain on one side of this interval.
Consequently,
\[
Z_r\longrightarrow+\infty
\quad\text{or}\quad
Z_r\longrightarrow-\infty
\qquad\text{almost surely}.
\]

We now establish the finiteness of the number of steps in the
unfavorable direction.

Let
\[
D_{r+1}
=(Z_{r+1}-Z_r)
-\mathbb E[Z_{r+1}-Z_r\mid\mathcal F_r].
\]
Then \((D_{r+1})_{r\geq0}\) is a sequence of martingale
differences. Moreover, since \(Z_{r+1}-Z_r\in\{-h,h\}\),
we have
\[
|D_{r+1}|\leq 2h.
\]
By the martingale strong law of large numbers,
\[
\frac{1}{n}\sum_{r=0}^{n-1}D_{r+1}
\longrightarrow 0
\qquad\text{almost surely}.
\]

We first consider the event
\[
A_+=\{Z_r\to+\infty\}.
\]
Fix \(R>0\), and define
\[
\gamma_R:=h\bigl(2\sigma(\beta R)-1\bigr)>0.
\]
Whenever \(Z_r\geq R\), the conditional drift satisfies
\begin{align*}
&\mathbb E[Z_{r+1}-Z_r\mid\mathcal F_r]\\
&=h\left(
2\mathbb P(Z_{r+1}=Z_r+h\mid\mathcal F_r)-1
\right)\\
&\geq h\bigl(2\sigma(\beta R)-1\bigr)
=\gamma_R.
\end{align*}
On \(A_+\), there exists an almost surely finite random time
\(T\) such that \(Z_r\geq R\) for all \(r\geq T\).
Consequently,
\[
\begin{aligned}
Z_n
&=Z_T+
\sum_{r=T}^{n-1}
\mathbb E[Z_{r+1}-Z_r\mid\mathcal F_r]
+\sum_{r=T}^{n-1}D_{r+1}\\
&\geq Z_T+\gamma_R(n-T)
+\sum_{r=T}^{n-1}D_{r+1}.
\end{aligned}
\]
Dividing by \(n\) and applying the martingale strong law gives
\[
\liminf_{n\to\infty}\frac{Z_n}{n}
\geq\gamma_R>0
\qquad\text{on }A_+.
\]

Furthermore,
\begin{align*}
\mathbb P(Z_{r+1}=Z_r-h\mid\mathcal F_r)
&\leq 1-\sigma(\beta Z_r)\\
&=\sigma(-\beta Z_r)\\
&\leq e^{-\beta Z_r}.
\end{align*}
Since \(Z_r\) eventually grows at least linearly on \(A_+\),
\[
\sum_{r=0}^{\infty}
\mathbb P(Z_{r+1}=Z_r-h\mid\mathcal F_r)
<\infty
\qquad\text{on }A_+.
\]
The conditional Borel--Cantelli lemma therefore yields
\[
\#\{r:Z_{r+1}-Z_r=-h\}<\infty
\qquad\text{on }A_+,
\quad\text{almost surely}.
\]

Finally, suppose that the transition probability satisfies the
equality
\[
\mathbb P(Z_{r+1}=Z_r+h\mid\mathcal F_r)
=\sigma(\beta Z_r)
\]
almost surely. Define $X_r=-Z_r$. Then $(X_r)_{r\geq0}$ is adapted
to the same filtration and
\[
X_{r+1}-X_r\in\{-h,h\}.
\]
Moreover, using the identity $1-\sigma(x)=\sigma(-x)$, we have
\[
\begin{aligned}
\mathbb P(X_{r+1}=X_r+h\mid\mathcal F_r)
&=\mathbb P(Z_{r+1}=Z_r-h\mid\mathcal F_r)\\
&=1-\mathbb P(Z_{r+1}=Z_r+h\mid\mathcal F_r)\\
&=1-\sigma(\beta Z_r)\\
&=\sigma(-\beta Z_r)\\
&=\sigma(\beta X_r).
\end{aligned}
\]
Therefore, $X_r$ satisfies the assumption of the main lemma
with equality. Applying the main lemma to $(X_r)_{r\geq0}$ yields
\[
\#\{r\geq0:X_{r+1}-X_r=-h\}<\infty
\quad\text{on }\{X_r\to+\infty\},
\]
almost surely. Since
\[
X_{r+1}-X_r=-(Z_{r+1}-Z_r)
\]
and
\[
\{X_r\to+\infty\}=\{Z_r\to-\infty\},
\]
the desired conclusion follows:
\[
\#\{r\geq0:Z_{r+1}-Z_r=h\}<\infty
\quad\text{on }\{Z_r\to-\infty\},
\]
almost surely.
\end{proof}

\begin{lemma}[At most one agent wins infinitely often]\label{Lemma:At most one agent wins infinitely often}
    Almost surely, there is at most one agent who wins infinitely many successful group competitions.
\end{lemma}

\begin{proof}
    Fix distinct agents \(i\) and \(j\). Observe the process only at the successive successful group competitions won by either \(i\) or \(j\). By Lemma~\ref{Lemma:Pairwise reinforcement}, the difference
\[
Z_r=P_i-P_j
\]
changes by \(+h\) when \(i\) wins and by \(-h\) when \(j\) wins. Wins by other agents do not change this difference.

At each such competition, conditional on the preceding history and on the occurrence of a win by either \(i\) or \(j\), the probability that \(i\) wins is
\[
\frac{\pi_i(P)}{\pi_i(P)+\pi_j(P)}.
\]
The same expression gives the conditional probability at the next such competition even when other agents win in the intervening steps: during those steps \(P_i-P_j\) remains unchanged, and the ratio estimate in Lemma~\ref{Lemma:Pairwise reinforcement} continues to hold.

It follows from Lemma~\ref{Lemma:Pairwise reinforcement} that
\[
\mathbb P(Z_{r+1}=Z_r+h\mid\mathcal F_r)
= \sigma(\beta Z_r).
\]
Thus, if the pairwise sequence is infinite, Lemma~\ref{Lemma:Escape of an adapted random walk} implies that either \(i\) wins only finitely many times or \(j\) wins only finitely many times.

Therefore, the probability that both \(i\) and \(j\) win infinitely many times is zero. Since there are only finitely many pairs of agents, almost surely no two agents win infinitely many times. 
\end{proof} 

\begin{proof}[\bf Proof of Theorem~\ref{Thm:Emergence of a unique dominant agent}]
By Lemma~\ref{Lemma:Infinitely many successful group competitions}, infinitely many successful group competitions occur almost surely. Since there are finitely many agents, at least one agent must win infinitely many times. Lemma~\ref{Lemma:At most one agent wins infinitely often} shows that this agent is unique. Denote it by \(I\).

To obtain the influence limits, observe that
\[
P_i(t)
=
P_i(0)+aN_i(t)
-\frac{a}{n-1}\sum_{k\neq i}N_k(t).
\]
Since \(N_I(t)\to\infty\) and \(N_j(t)\) is eventually constant for every \(j\neq I\), we obtain
\[
P_I(t)\longrightarrow+\infty,
\qquad
P_j(t)\longrightarrow-\infty
\quad(j\neq I).
\]
This proves Theorem~\ref{Thm:Emergence of a unique dominant agent}.
\end{proof}

\begin{proof}[\bf Proof of Theorem~\ref{Thm:Finite-time stabilization of the garbage distribution}]
Because every agent other than \(I\) wins only finitely many times, there is an almost surely finite time after which \(I\) is the only agent who can win a successful group competition. Since \(I\) wins infinitely many times, it eventually wins again after this time. At that competition, it disposes of all its garbage, so its garbage becomes zero. Every subsequent successful competition is also won by \(I\), whose garbage is then zero. Hence no subsequent garbage transfer occurs, and the entire garbage vector remains constant. This proves Theorem~\ref{Thm:Finite-time stabilization of the garbage distribution}.
\end{proof}

\section{Discussion and further study}\label{Sec:Discussion and further study}

This paper investigates a stochastic group-competition model on complete networks, in which an agent is selected to compete simultaneously against all other agents. The probability of winning each pairwise competition is determined by a Fermi rule based on the difference in social influence. An agent wins the group competition only if it defeats every opponent. Upon winning, the agent completely disposes of its garbage, while its social influence increases and the influences of all other agents decrease.

The main results reveal a strong asymptotic phenomenon. Almost surely, there exists a unique agent who wins infinitely many group competitions, whereas every other agent wins only finitely many times. Consequently, the social influence of the dominant agent diverges to \(+\infty\), while the influences of all other agents diverge to \(-\infty\). Thus, despite the symmetry of the competition mechanism, the system spontaneously develops a pronounced hierarchy of social influence.

An important feature of the analysis is the pairwise comparison of social influences. On a complete graph, whenever an agent other than \(i\) and \(j\) wins a group competition, the influences of \(i\) and \(j\) decrease by the same amount. Their influence difference therefore remains unchanged. In contrast, a victory by either member of the pair reinforces its relative advantage. Furthermore, the Fermi competition probabilities imply that an agent with greater influence has a strictly larger probability of winning than its opponent, conditional on one of the two agents winning. This reinforcement mechanism is the key to establishing the emergence of a unique dominant agent.

The influence polarization result also has a direct consequence for garbage dynamics. Once the dominant agent has disposed of its garbage, every subsequent successful group competition is won by that agent. Since its garbage is already zero, no further garbage transfer takes place. Hence, the entire garbage distribution becomes constant after a finite random time. This result is stronger than asymptotic convergence of the garbage vector: stabilization occurs in finite time almost surely.

It is worth emphasizing that finite-time stabilization does not necessarily imply complete garbage concentration. The limiting garbage distribution may assign positive amounts of garbage to several nondominant agents. The result instead identifies a specific mechanism through which garbage redistribution eventually ceases: the emergence of an agent who dominates all future successful group competitions and has already disposed of its own garbage.

Several directions remain open for further investigation.

First, an important question is whether the complete-graph assumption can be relaxed. The proof relies on the fact that the influence difference between any two agents is unaffected by victories of other agents. This property generally fails on noncomplete graphs, where different agents may have different neighborhoods. It would be interesting to identify graph classes for which an appropriate pairwise comparison argument remains valid and to determine whether the emergence of a unique dominant agent can still be established.

Second, one may consider alternative group-competition rules. In the present model, the challenger must defeat every opponent to win. A natural extension is to require the challenger to defeat at least a prescribed number of opponents, or to introduce a threshold depending on the size of the competing group. Such modifications would change the winning probabilities and may lead to different influence and garbage dynamics.

Third, the role of the Fermi parameter \(\beta\) deserves further investigation. The present results hold for every \(\beta>0\), indicating that the qualitative asymptotic behavior does not depend on the strength of selection. Nevertheless, the parameter may substantially affect the time required for a dominant agent to emerge and for the garbage distribution to stabilize. Quantifying these transient behaviors is a natural problem for future work.

Finally, one may investigate partial garbage disposal. Instead of completely disposing of its garbage, a winning agent could dispose of only a fixed fraction of its current amount. In that setting, the dominant agent may no longer become permanently free of garbage after a single victory. Whether the garbage distribution still converges, and under what conditions it stabilizes or concentrates, remains an interesting mathematical question.

Overall, this work provides a rigorous example in which reinforcement through stochastic group competition produces both asymptotic social influence polarization and finite-time stabilization of a conserved resource distribution. Understanding how these phenomena change under different network structures and competition mechanisms offers several promising directions for further research.

\section{Statements and Declarations}

\subsection{Competing Interests}
The author is partially funded by an NSTC grant.

\subsection{Data Availability}
No associated data were used in this study.


\begin{thebibliography}{10}

\bibitem{castellano2009statistical}
Claudio Castellano, Santo Fortunato, and Vittorio Loreto.
\newblock Statistical physics of social dynamics.
\newblock {\em Reviews of modern physics}, 81(2):591--646, 2009.

\bibitem{watts1998collective}
Duncan~J Watts and Steven~H Strogatz.
\newblock Collective dynamics of ‘small-world’networks.
\newblock {\em nature}, 393(6684):440--442, 1998.

\bibitem{szabo2007evolutionary}
Gy{\"o}rgy Szab{\'o} and Gabor Fath.
\newblock Evolutionary games on graphs.
\newblock {\em Physics reports}, 446(4-6):97--216, 2007.

\bibitem{nowak2006evolutionary}
Martin~A Nowak.
\newblock {\em Evolutionary dynamics: exploring the equations of life}, volume 1115.
\newblock Belknap Press of Harvard University Press, Cambridge, MA, 2006.

\bibitem{french1956formal}
John~RP French~Jr.
\newblock A formal theory of social power.
\newblock {\em Psychological review}, 63(3):181, 1956.

\bibitem{degroot1974reaching}
Morris~H DeGroot.
\newblock Reaching a consensus.
\newblock {\em Journal of the American Statistical association}, 69(345):118--121, 1974.

\bibitem{friedkin1990social}
Noah~E Friedkin and Eugene~C Johnsen.
\newblock Social influence and opinions.
\newblock {\em Journal of mathematical sociology}, 15(3-4):193--206, 1990.

\bibitem{rainer2002opinion}
Hegselmann Rainer and Ulrich Krause.
\newblock Opinion dynamics and bounded confidence: models, analysis and simulation.
\newblock {\em Journal of Artificial Societies and Social Simulation}, 5(3), 2002.

\bibitem{lanchier2022consensus}
Nicolas Lanchier and Hsin-Lun Li.
\newblock Consensus in the hegselmann--krause model: N. lanchier, h.-l. li.
\newblock {\em Journal of Statistical Physics}, 187(3):20, 2022.

\bibitem{li2024imitation}
Hsin-Lun Li.
\newblock An imitation model based on the majority.
\newblock {\em Statistics \& Probability Letters}, 206:110007, 2024.

\bibitem{traulsen2006stochastic}
Arne Traulsen, Martin~A Nowak, and Jorge~M Pacheco.
\newblock Stochastic dynamics of invasion and fixation.
\newblock {\em Physical Review E—Statistical, Nonlinear, and Soft Matter Physics}, 74(1):011909, 2006.

\bibitem{traulsen2007pairwise}
Arne Traulsen, Jorge~M Pacheco, and Martin~A Nowak.
\newblock Pairwise comparison and selection temperature in evolutionary game dynamics.
\newblock {\em Journal of theoretical biology}, 246(3):522--529, 2007.

\bibitem{traulsen2006stochasticity}
Arne Traulsen, Jorge~M Pacheco, and Lorens~A Imhof.
\newblock Stochasticity and evolutionary stability.
\newblock {\em Physical Review E—Statistical, Nonlinear, and Soft Matter Physics}, 74(2):021905, 2006.

\bibitem{ohtsuki2006simple}
Hisashi Ohtsuki, Christoph Hauert, Erez Lieberman, and Martin~A Nowak.
\newblock A simple rule for the evolution of cooperation on graphs and social networks.
\newblock {\em Nature}, 441(7092):502--505, 2006.

\bibitem{roca2009evolutionary}
Carlos~P Roca, Jos{\'e}~A Cuesta, and Angel S{\'a}nchez.
\newblock Evolutionary game theory: Temporal and spatial effects beyond replicator dynamics.
\newblock {\em Physics of life reviews}, 6(4):208--249, 2009.

\bibitem{hirai2006coalition}
Toshiyuki Hirai, Takuya Masuzawa, and Mikio Nakayama.
\newblock Coalition-proof nash equilibria and cores in a strategic pure exchange game of bads.
\newblock {\em Mathematical Social Sciences}, 51(2):162--170, 2006.

\bibitem{li2025multilayer}
Hsin-Lun Li.
\newblock The multilayer garbage disposal game.
\newblock {\em Journal of Difference Equations and Applications}, 31(8):1162--1168, 2025.

\end{thebibliography}
\end{document}